\documentclass[amsthm,reqno,12pt]{amsart}
\usepackage[utf8]{inputenc}
\usepackage[english]{babel}
\usepackage[symbol]{footmisc}
\usepackage{amssymb,amsmath,amsthm,amsfonts,xcolor,enumerate,hyperref,comment,longtable,cleveref}

\usepackage{times}
\usepackage{cite}
\usepackage{pdflscape}
\usepackage{ulem}
\usepackage[mathcal]{euscript}
\usepackage{tikz}
\usepackage{hyperref}
\usepackage{cancel} 
\usepackage{stmaryrd}
\usepackage[all]{xy}
\usepackage{pdfsync}
\usepackage{ytableau}
\usepackage{rotating}

\usepackage{amsmath,amssymb,amsthm}
\usepackage{microtype}
\usepackage[margin=28mm]{geometry}

\newtheorem{theorem}{Theorem}[section]
\newtheorem{lemma}[theorem]{Lemma}
\newtheorem{proposition}[theorem]{Proposition}
\newtheorem{corollary}[theorem]{Corollary}
\theoremstyle{definition}
\newtheorem{example}[theorem]{Example}
\newtheorem{remark}[theorem]{Remark}
\numberwithin{equation}{section}

\newcommand{\K}{\mathbb{K}}
\newcommand{\PP}{\mathbb{P}}
\newcommand{\TP}{\mathcal{T}}
\newcommand{\V}{\mathcal{V}}
\newcommand{\W}{\mathcal{W}}
\newcommand{\Lie}{\operatorname{Lie}}

\begin{document}

\title[Distributive lattices and Lie-solvability]
{Distributive subvariety lattices and
Lie-solvability of transposed Poisson algebras}

\author{F.~Mashurov}

\address{Shenzhen International Center for Mathematics, Southern University of Science and Technology, Shenzhen, China}
\address{SDU University, Kaskelen, Kazakhstan}
\email{f.mashurov@gmail.com}


\date{}

\begin{abstract} We study polynomial identities of transposed Poisson algebras over a field of characteristic zero. We describe a family of varieties
$\V_\rho$ defined by two additional identities of degree three and show that
every variety of transposed Poisson algebras with a distributive
lattice of subvarieties is contained in some $\V_\rho$.
We determine the multilinear components of these varieties and find necessary and sufficient conditions for the distributivity of their
lattices of subvarieties. We also prove that if a transposed Poisson algebra $A$ satisfies the condition $A^{(k)}=0$, then
$[A,A]^{2^k-1}=0$.
\end{abstract}

\maketitle

\section{Introduction}

A vector space $A$, equipped with a commutative associative multiplication and a Lie bracket, is called a transposed Poisson algebra if, for all $x, y, z \in A$, the following relation holds:
\begin{equation}\label{tp}
2z[x,y]=[zx,y]+[x,zy].
\end{equation}
Such algebras were introduced in~\cite{BBGW}, who proposed methods for constructing them from Novikov–Poisson algebras and also pointed out their application in the theory of $3$-Lie algebras. For $n$-ary analogues of transposed Poisson algebras, see \cite{MF1}. An important example is provided by commutative associative algebras endowed with a derivation $D$ and the Lie bracket defined by \begin{equation}\label{derbr}
[x,y]=xD(y)-D(x)y
\end{equation} that satisfies identity~\eqref{tp}. Moreover, if the associative algebra contains a multiplicative identity, then any transposed Poisson bracket is of precisely this form, with $D(x)=[1,x]$~\cite{BBGW}. A survey of transposed Poisson
structures and related problems is given in~\cite{BFK}.

Polynomial identities of transposed Poisson algebras have also been studied through their connections to other varieties. Sartaev~\cite{Sar} proved that they coincide with Gelfand–Dorfman algebras in which the Novikov multiplication is commutative. Abdukhalikov and Sartayev~\cite{AS} constructed linear
bases of free metabelian transposed Poisson algebras and free metabelian F-manifold algebras. In the case of characteristic zero, Dzhumadil'daev~\cite{Dzh} obtained an equivalent characterisation  via the polarization of weak Leibniz algebras and proved that the corresponding quadratic operad is self-dual but not a Koszul operad. Dzhumadil'daev, Ismailov, and the author of the present paper~\cite{DIM} obtained a characterisation of algebras with a derivation that are simultaneously generalized Poisson algebras and transposed Poisson algebras.

The problem of describing varieties of algebras using a distributive lattice of subvarieties was posed by Bokut~\cite[Problem~1.179]{DN}.
Over a field of characteristic zero, this problem was solved for associative algebras by Ananin and Kemer~\cite{AK}. Recently, similar results were obtained for Novikov algebras by Dotsenko and Zhakhaev~\cite{DZ}, and for bicommutative algebras by Drenskii and Zhakhaev~\cite{DrZ}.

In this paper, we investigate a family of subvarieties defined by degree-three identities in the variety of transposed Poisson algebras and determine the conditions under which their lattices of subvarieties are distributive.
Let $\TP$ be the variety of transposed Poisson algebras and let $P_n(\W)$ denote the multilinear component of degree $n$ of the free algebra in a variety $\W$. Let $S^\mu$ be the irreducible $S_n$-module corresponding to a partition $\mu \vdash n$, and let $\Lie(n)$ denote the multilinear component of the free Lie algebra. First, we show that
\[
P_3(\TP) \cong 2S^{(3)} \oplus 2S^{(2,1)}.
\]
Thus, a subvariety with a distributive lattice of subvarieties must satisfy an identity of degree three corresponding to each of these two isotypic components.

For
\[
\rho=((\alpha:\beta),(\gamma:\delta))
\in\PP^1(\K)\times\PP^1(\K),
\]
let $\V_\rho$ be the subvariety of $\TP$ defined by identities
\begin{equation}\label{cubicseeds}
\alpha x^3+\beta[x^2,x]=0,\qquad
\gamma x[x,y]+\delta[[x,y],x]=0.
\end{equation}
The member with $\alpha=\delta=0$ is the intersection of the varieties
of Poisson and transposed Poisson algebras; see Theorem~\ref{d0} and \cite{BBGW}.
For a subvariety $\W$ of $\TP$, denote by $\W_{\Lie}$ its subvariety
defined by $xy=0$, considered as a variety of Lie algebras. We obtain the
following result.

\begin{theorem}\label{main}
Let $\K$ be a field of characteristic zero. For every $\rho$, we have
$$
P_1(\V_\rho)\cong S^{(1)},\qquad
P_2(\V_\rho)\cong S^{(2)}\oplus S^{(1,1)},\qquad
P_3(\V_\rho)\cong S^{(3)}\oplus S^{(2,1)}.
$$
For every $n\ge4$,
\[
P_n(\V_\rho)\cong
\begin{cases}
S^{(n)},&\delta\ne0,\ \alpha=0,\\
0,&\delta\ne0,\ \alpha\ne0,\\
S^{(n)}\oplus\Lie(n),&\delta=0,\ \alpha\beta=0,\\
\Lie(n),&\delta=0,\ \alpha\beta\ne0.
\end{cases}
\]
The lattice $L(\V_\rho)$ is distributive if and only if
$L((\V_\rho)_{\Lie})$ is distributive, and these conditions hold true
if and only if $\delta\neq0$. Every subvariety of $\TP$ with a
distributive lattice of subvarieties is contained in some $\V_\rho$.
\end{theorem}


The identities of degree three also impose restrictions on the commutator ideal.
When $\delta\ne0$, we obtain $[A,A]^2=0$ and
$[[A,A],[A,A]]=0$ for every $A\in\V_\rho$. This leads us to consider
products of commutator ideals in arbitrary transposed Poisson algebras
and their relation to Lie-solvability.
Products of commutator ideals of Novikov, bicommutative and assosymmetric
algebras were considered in~\cite{KMNZ}. Lie-solvable Tulenbaev, Umirbaev and Zhelyabin~\cite{TUZ} proved
that a Novikov algebra over a field of characteristic
different from two is Lie-solvable if and only if its commutator ideal is right nilpotent. Lie-solvability of Poisson algebras studied by
Siciliano and Usefi~\cite{SU}, they showed that the
Poisson ideal generated by the Lie brackets of  a Lie-solvable Poisson algebra over a field of characteristic
different from two is nil.

For transposed Poisson algebras, Fern\'andez Ouaridi~\cite{FO}
proved that, in finite dimension over an algebraically closed field of
characteristic zero, a perfect Lie bracket forces the associative
multiplication to be nilpotent. See also~\cite{FOnew} for more recent results.  In~\cite{KLZ}, it was proved that every complex finite-dimensional solvable Lie algebra admits a nontrivial transposed Poisson structure.
Jin and Hong~\cite{JH} studied nilpotency and Frattini theory. In
particular, they proved that $[I,J]$ is an ideal for any two ideals $I,J$,
and that $[A,A]$ is a nilpotent ideal when $A$ is finite-dimensional and
Lie-nilpotent~\cite{JH}.

We obtain the associative nilpotency of $[A,A]$ under the weaker  hypothesis, without the finite-dimensionality assumption, and give an exact estimate in terms of the derived length. We set
$A^{(0)}=A$ and $A^{(k+1)}=[A^{(k)},A^{(k)}]$. The powers of subspaces in the following theorem are taken with respect to associative multiplication.

\begin{theorem}\label{mainideals}
Let $A$ be a transposed Poisson algebra over a field
of characteristic different from two. If $A^{(s)}=0$ for some $s\ge1$, then
\[
[A,A]^{2^s-1}=0.
\]
For every $s\ge2$, the exponent $2^s-1$ is best possible.

Moreover, if $A$ is unital, then the following conditions
are equivalent:
\begin{enumerate}
\item $A$ is Lie-solvable;
\item $[A,A]$ is nilpotent as an associative algebra;
\item $[A,A]$ is nilpotent as a Lie algebra.
\end{enumerate}
\end{theorem}

Theorem~\ref{mainideals} is proved in Section~7. 

In Sections~2--6, we consider all algebras over a field $\K$ of
characteristic zero. In Section~7, we assume that
$\operatorname{char}\K\ne2$. The associative multiplication is written
as concatenation. Algebras are not assumed to have a unit. 
An ideal is a subspace is an ideal with respect to both
multiplications.

\section{Preliminaries}

We first recall two identities from~\cite{BBGW} and give their proofs.
Summing~\eqref{tp} by the cyclic permutations of $x,y,z$, we obtain the following:
\begin{equation}\label{cyc}
x[y,z]+y[z,x]+z[x,y]=0.
\end{equation}

\begin{lemma}\label{fourvar}
Every transposed Poisson algebra over a field of characteristic
different from $2$ satisfies
\begin{equation}\label{fv}
[xu,yv]+[xv,yu]=2uv[x,y].
\end{equation}
\end{lemma}

\begin{proof}
Multiplying~\eqref{tp} by $2v$ and applying the same identity to the
terms on the right, we get
\[
4uv[x,y]=[uvx,y]+[ux,vy]+[vx,uy]+[x,uvy].
\]
Since $[uvx,y]+[x,uvy]=2uv[x,y]$, the result follows.
\end{proof}

By~\eqref{fv},
\begin{align*}
[xy,zu]+[xz,yu]&=2yz[x,u],\\
[xy,zu]+[xu,yz]&=2yu[x,z],\\
[xz,yu]+[xu,yz]&=2zu[x,y].
\end{align*}
Summing the first two equalities and subtracting the third, we obtain
\begin{equation}\label{pairs}
[xy,zu]=yz[x,u]+yu[x,z]-zu[x,y].
\end{equation}

Put
\[
t(x,y,z)=[xy,z]+[yz,x]+[zx,y].
\]
Note that $t(x,y,z)$ is symmetric in $x,y,z$.

\begin{lemma}\label{keyid}
Every transposed Poisson algebra over a field of characteristic different from $2$ satisfies the following identity
\begin{equation}\label{key}
xy[z,u]=u\,t(x,y,z)-z\,t(x,y,u).
\end{equation}
\end{lemma}

\begin{proof}
By~\eqref{tp},
\begin{align*}
2u[xy,z]&=[xyu,z]+[xy,zu],\\
2z[xy,u]&=[xyz,u]+[xy,zu],\\
2xy[z,u]&=[xyz,u]-[xyu,z].
\end{align*}
Hence
\begin{equation}\label{id:l221}
-xy[z,u]=u[xy,z]-z[xy,u].
\end{equation}

Using~\eqref {tp} in the following four terms gives
\begin{align*}
&u[yz,x]-z[yu,x]+u[zx,y]-z[ux,y]\\
&\qquad=\tfrac12\bigl([yz,xu]-[yu,zx]+[zx,yu]-[ux,zy]\bigr)\\
&\qquad=[zy,ux]+[zx,uy]
 =2xy[z,u],
\end{align*}
where the last equality follows from~\eqref{fv}.
Thus, we have $$2xy[z,u]=u[yz,x]-z[yu,x]+u[zx,y]-z[ux,y].$$

Adding it with \eqref{id:l221}, we get~\eqref{key}.
\end{proof}

For the Lie bracket \eqref{derbr}  in the example given in the introduction, a direct calculation gives
$t(x,y,z)=-D(xyz)$. Thus~\eqref{key} agrees with the Leibniz rule for $D$.

Let $\W$ be a subvariety of $\TP$. The space $P_n(\W)$ consists of the
multilinear component of
$\W$. We call a monomial mixed if it contains both
multiplications. The component without brackets is
$\K x_1\cdots x_n\cong S^{(n)}$, and the component without associative products is
$\Lie(n)$.   The symmetric group $S_n$ acts by permuting the variables. 

We shall use the following criterion~\cite[Proposition~2.3]{DZ}.

\begin{proposition}\label{crit}
The lattice $L(\W)$ is distributive if and only if every irreducible
$S_n$-module occurs in $P_n(\W)$ with multiplicity at most one, for all
$n\ge1$.
\end{proposition}

\section{Cubic identities}

Put $p=x_1x_2x_3$ and
\[
u_1=[x_1x_2,x_3],\qquad
u_2=[x_2x_3,x_1],\qquad
u_3=[x_3x_1,x_2].
\]
The identity~\eqref{tp} gives
\begin{equation}\label{uxbr}
\begin{aligned}
2x_1[x_2,x_3]&=u_1-u_3,\\
2x_2[x_3,x_1]&=u_2-u_1,\\
2x_3[x_1,x_2]&=u_3-u_2.
\end{aligned}
\end{equation}

\begin{lemma}\label{uind}
The elements $u_1,u_2,u_3$ are linearly independent in $P_3(\TP)$.
\end{lemma}

\begin{proof} To show linear independence, we consider $A=\K[x]$ with $D=d/dx$ and the bracket~\eqref{derbr}. For
$x_i=x^{a_i}$, where $a_i$ are positive integers, we have
\[
u_1=(a_3-a_1-a_2)x^{a_1+a_2+a_3-1},
\]
and analogous formulas hold for $u_2,u_3$. If
$c_1u_1+c_2u_2+c_3u_3=0$ is an identity, then
\[
c_1(a_3-a_1-a_2)+c_2(a_1-a_2-a_3)
+c_3(a_2-a_3-a_1)=0
\]
for all $a_1,a_2,a_3$. Comparing coefficients, we obtain

\[
\begin{cases}
-c_1+c_2-c_3=0,\\
-c_1-c_2+c_3=0,\\
c_1-c_2-c_3=0.
\end{cases}
\]
Hence $c_1=c_2=c_3=0$.
\end{proof}

\begin{proposition}\label{P3}
We have
\[
P_3(\TP)=\K p\oplus\operatorname{span}\{u_1,u_2,u_3\}
\oplus\Lie(3)
\cong2S^{(3)}\oplus2S^{(2,1)}.
\]
\end{proposition}

\begin{proof}
The three summands contain zero, one and two Lie brackets, respectively.
Every monomial with one Lie bracket is a linear combination of $u_1,u_2,u_3$
by~\eqref{uxbr}. These elements are independent by Lemma \ref{uind}.
 Thus, their span is the permutation module
$S^{(3)}\oplus S^{(2,1)}$. Finally, $\Lie(3)\cong S^{(2,1)}$.
\end{proof}

For $\rho=((\alpha:\beta),(\gamma:\delta))
\in\PP^1(\K)\times\PP^1(\K)$, put
\begin{align}
F_{\alpha,\beta}(x_1,x_2,x_3)
 &:=3\alpha x_1x_2x_3+\beta t(x_1,x_2,x_3),\label{F}\\
G_{\gamma,\delta}(x_1,x_2,x_3)
&:=\gamma\bigl(x_1[x_2,x_3]+x_2[x_1,x_3]\bigr)\notag+\delta\bigl([[x_1,x_3],x_2]+[[x_2,x_3],x_1]\bigr).
 \label{G}
\end{align}
The complete linearization of the first polynomial
in~\eqref{cubicseeds} is $2F_{\alpha,\beta}$. Linearizing the repeated
variable of the second polynomial gives $G_{\gamma,\delta}$. Hence
$\V_\rho$ is defined in $\TP$ by $F_{\alpha,\beta}=G_{\gamma,\delta}=0$.

\begin{proposition}\label{cubicquot} Let $\rho=((\alpha:\beta),(\gamma:\delta))
\in\PP^1(\K)\times\PP^1(\K)$.
Then 
\begin{enumerate}
\item for any $(\alpha:\beta),(\gamma:\delta)\in\PP^1(\K)$,
the polynomials $F_{\alpha,\beta}$ and $G_{\gamma,\delta}$
generate irreducible $S_3$-submodules of $P_3(\TP)$
isomorphic to $S^{(3)}$ and $S^{(2,1)}$, respectively.

\item for every $\rho$, we have
\[
P_3(\V_\rho)\cong S^{(3)}\oplus S^{(2,1)}.
\]

\item if the lattice $L(\W)$ of subvarieties of a variety
$\W\subseteq\TP$ is distributive, then
$\W\subseteq\V_\rho$ for some $\rho$.
\end{enumerate}
\end{proposition}

\begin{proof}
By Proposition~\ref{P3}, we have
\[
P_3(\TP)\cong 2S^{(3)}\oplus 2S^{(2,1)}.
\]
Since the subspace of symmetric polynomials in $P_3(\TP)$
is spanned by $x_1x_2x_3$ and $t(x_1,x_2,x_3)$, every
one-dimensional submodule is generated by a polynomial
of the form
$F_{\alpha,\beta}.$

Now, we consider the submodules isomorphic to $S^{(2,1)}$.
By Proposition \ref{P3}, the sum of all such submodules is
$U\oplus\Lie(3)$, where
\[
U=\operatorname{span}_{\K}\{u_1-u_2,u_1-u_3\}
\cong\Lie(3)\cong S^{(2,1)}.
\]
In each copy of $S^{(2,1)}$, the subspace of elements invariant under the transposition $(12)$ is one-dimensional. In $U$ and $\Lie(3)$, using \eqref{uxbr} we obtain that these subspaces
are spanned by
\[
G_{1,0}(x,y,z)=\frac12(2u_1-u_2-u_3)
\]
and by the Jacobi identity
\[
G_{0,1}(x,y,z)=2[[x_1,x_3],x_2]-[[x_1,x_2],x_3],
\]
respectively.

Therefore, every irreducible submodule isomorphic to
$S^{(2,1)}$ is generated by a polynomial of the form
\[
G_{\gamma,\delta}(x,y,z)=\gamma G_{1,0}(x,y,z)+\delta G_{0,1}(x,y,z).
\]

Conversely, by the definition of $G_{\gamma,\delta}$,
we have
\[
G_{\gamma,\delta}(x_1,x_2,x_3)
=G_{\gamma,\delta}(x_2,x_1,x_3)
\]
and
\[ G_{\gamma,\delta}(x_1,x_2,x_3)
+G_{\gamma,\delta}(x_2,x_3,x_1)
+G_{\gamma,\delta}(x_3,x_1,x_2)=0.\]
Hence, the submodule generated by $G_{\gamma,\delta}$
has dimension at most two. Since
$G_{\gamma,\delta}$ is a nonzero element of
$U\oplus\Lie(3)$, this submodule is isomorphic to
$S^{(2,1)}$. This proves (1).

Since $\V_\rho$ is defined in $\TP$ by the identities
$F_{\alpha,\beta}=0$ and $G_{\gamma,\delta}=0$,
its multilinear component of degree three is obtained
from $P_3(\TP)$ by factoring out the submodules generated
by these two polynomials. Thus, by (1), we have
\[
P_3(\V_\rho)\cong S^{(3)}\oplus S^{(2,1)}.
\]

Finally, suppose that $L(\W)$ is distributive.
By Proposition~\ref{crit}, each irreducible
$S_3$-module occurs in $P_3(\W)$ with multiplicity
at most one. Therefore, the space of multilinear
identities of degree three of $\W$, considered in
$P_3(\TP)$, contains at least one copy of $S^{(3)}$
and one copy of $S^{(2,1)}$.

By (1), $\W$ satisfies the identities
$F_{\alpha,\beta}=0$ and $G_{\gamma,\delta}=0$
for some $(\alpha:\beta),(\gamma:\delta)\in\PP^1(\K)$.
Consequently, $\W\subseteq\V_\rho$.
\end{proof}

Next, we consider the consequences of $F_{\alpha,\beta}(x_1,x_2,x_3)=0$.

\begin{lemma}\label{Fcons}
Every transposed Poisson algebra satisfying $F_{\alpha,\beta}=0$
satisfies
\begin{gather}
xy[z,u]=0,\qquad [xy,zu]=0,\label{Fc1}\\
x[yz,u]=0,\qquad [xyz,u]=0,\label{Fc2}\\
\alpha xyzu=0.\label{Fc3}
\end{gather}
In particular, every monomial of degree four with exactly one Lie bracket
vanishes.
\end{lemma}

\begin{proof}
If $\beta=0$, then $\alpha\neq 0$, and the identity
$F_{\alpha,0}(x,y,z)=0$ gives $xyz=0$.

By identity \eqref{pairs} and  $xyz=0$ we have $[xy,zu]=0$. 

By identity \eqref{tp} and the identities obtained above, we have
$$2x[yz,u]=[xyz,u]+[yz,xu]=0.$$
Thus, all identities \eqref{Fc1}, \eqref{Fc2}, and \eqref{Fc3} are valid.

Now,let $\beta\neq 0$ and put $\mu=-3\alpha/\beta$. Then $F_{\alpha,\beta}(x,y,z)=0$ gives 
$t(x,y,z)=\mu xyz$. By Lemma~\ref{keyid},
\[
xy[z,u]=\mu(u xyz-z xyu)=0.
\]
Also, $[xy,zu]=0$ by \eqref{pairs}. 

By identity~\eqref{tp} we have
\[
0=2xy[z,u]=[xyz,u]-[xyu,z].
\]
Hence, $[xyz,u]=[xyu,z]$. Similarly, using
$[yz,xu]=0$, we obtain
\[
2x[yz,u]=[xyz,u]+[yz,xu]=[xyz,u].
\]
Since $[xyz,u]=[xyu,z]$ and the associative product is
commutative, the expression $[xyz,u]$ is symmetric in all
four variables. Using the identities obtained above, we have
\begin{align*}
0&=F_{\alpha,\beta}(xy,z,u)\\
 &=3\alpha xyzu
 +\beta([xyz,u]+[zu,xy]+[xyu,z])\\
 &=3\alpha xyzu+2\beta[xyz,u].
\end{align*}
On the other hand, using $2x[yz,u]=[xyz,u]$ we have
\begin{align*}
0&=2uF_{\alpha,\beta}(x,y,z)\\
 &=6\alpha xyzu
 +2\beta u([xy,z]+[yz,x]+[zx,y])\\
 &=6\alpha xyzu+3\beta[xyz,u].
\end{align*}
Subtracting the second equality from twice the first one,
we obtain $\beta[xyz,u]=0$. Since $\beta\ne0$, we have
$[xyz,u]=0$. Consequently, $x[yz,u]=0$ and $\alpha xyzu=0$.
This completes the proof.
\end{proof}

\section{The case \texorpdfstring{$\delta=0$}{delta = 0}}

In this section, we describe the multilinear components of the free algebra in $\V_\rho$ for $\delta=0$. We show that the lattice of subvarieties of $\V_\rho$ is not distributive.

Let $\delta=0$. Then $\gamma\ne0$, and $G_{\gamma,0}(x,y,z)=0$ gives
$x[z,y]+z[x,y]=0$. Therefore,
\[
x[y,z]=y[z,x]=z[x,y].
\]
By the identity \eqref{cyc}, we obtain
\begin{equation}\label{xbr}
x[y,z]=0.
\end{equation}
Conversely, this identity implies $G_{\gamma,0}(x,y,z)=0$. 

By the identities \eqref{tp} and \eqref{xbr}, we
have $[zx,y]=[zy,x]$. Thus $[xy,z]$ is symmetric in its three variables,
and $F_{\alpha,\beta}(x,y,z)=0$ becomes
\begin{equation}\label{Fd0}
\alpha xyz+\beta[xy,z]=0.
\end{equation}

Hence $\V_\rho$ is defined in $\TP$ by the identities \eqref{xbr} and~\eqref{Fd0}.

Moreover, applying identities \eqref{tp} and \eqref{xbr}, we get
\[
0=2x[y,[z,u]]=[xy,[z,u]]+[y,x[z,u]]=[xy,[z,u]].
\]
Therefore
\begin{equation}\label{d0b}
[xy,[z,u]]=0.
\end{equation}

Put $q_2=x_1x_2$ and $q_n=[q_{n-1},x_n]$ for $n\ge3$. Thus
\[
q_n(x_1,\ldots,x_n)
=[\cdots[[x_1x_2,x_3],x_4],\ldots,x_n].
\]

\begin{lemma}\label{qn}
Let $\W$ be the variety of transposed Poisson algebras defined by
$xyz=0$ and $x[y,z]=0$. For every $n\ge3$, its mixed multilinear
component is one-dimensional and is spanned by $q_n(x_1,\ldots,x_n)$. The polynomial
$q_n(x_1,\ldots,x_n)$ is symmetric in all its variables.
\end{lemma}

\begin{proof}
This is the case $\beta=\delta=0$, so Lemma~\ref{Fcons} and~\eqref{d0b}
hold. We first prove that, for $m\ge2$,
\begin{equation}\label{q1}
[q_m,[a,b]]=0,\qquad [q_m,ab]=0
\end{equation}
for all $a,b$. For case $m=2$, follows from the identity \eqref{d0b} and Lemma~\ref{Fcons}.
Suppose that the first identity holds for $m\geq2$. By the Jacobi identity and hypothesis, we have
\begin{align*}
[q_{m+1},[a,b]]=[[q_{m},x_{m+1}],[a,b]]
 &=[q_m,[x_{m+1},[a,b]]]
   -[x_{m+1},[q_m,[a,b]]]=0.
\end{align*}
If $m\geq3$, then $q_m=[q_{m-1},x_m]$. Hence
$aq_m=a[q_m,b]=0$ by the identity~\eqref{xbr}, and
\[
0=2a[q_m,b]=[aq_m,b]+[q_m,ab]=[q_m,ab].
\]
This proves the identities~\eqref {q1}.

We now show by induction that every mixed multilinear monomial of
degree $n$ is zero or is equal to $\pm q_n$, up to a permutation of
variables.

For $n=2$, the statement follows from the definition of $q_2$. By the identities $xyz=0$ and \eqref{xbr}, an associative product of two monomials is zero when at least one of them has degree greater than one.

Therefore, for $n\ge3$, every nonzero mixed monomial has the form $[c,d]$. We may assume that $c$
contains an associative product. By the induction
hypothesis, $c$ is equal to $\pm q_m$, up to a permutation
of variables.

If $d$ is a generator, then by the definition of $q_n$
we obtain $\pm q_n$, up to a permutation of variables.
If $d$ is an associative monomial or a Lie bracket,
then $[c,d]=0$ by the identities \eqref{q1}.
This completes the induction.

The polynomial $q_3$ is symmetric. Also, by the Jacobi identity and \eqref{q1}, 
\[
[[q_m,x_i],x_j]-[[q_m,x_j],x_i]=[q_m,[x_i,x_j]]=0.
\]
Hence, the variables in positions $3,\ldots,n $ can be interchanged. Therefore, $q_n$ is
symmetric.

Now we show that $q_n\neq0$ in $\W$.
Let $B$ be an algebra with basis $e_1,\ldots,e_n$ and
multiplications
\[
e_1\cdot e_1=e_2,\qquad
[e_i,e_1]=-[e_1,e_i]=e_{i+1},\quad 2\le i\le n-1,
\]
where all other products are zero.
It is easy to see that this algebra $(B,\cdot,[\cdot,\cdot])$ in $\W$.
 Moreover,
\[
q_n(e_1,\ldots,e_1)=e_n\ne0.
\]
This completes the proof.

\end{proof}

\begin{theorem}\label{d0}
Let $\delta=0$. For every $n\ge4$,
\[
P_n(\V_\rho)\cong
\begin{cases}
S^{(n)}\oplus\Lie(n),&\alpha\beta=0,\\
\Lie(n),&\alpha\beta\ne0.
\end{cases}
\]
If $\alpha=0$, the trivial summand is spanned by $x_1\cdots x_n$.
If $\beta=0$, it is spanned by $q_n$.
\end{theorem}

\begin{proof}
Since every Lie algebra with zero associative product
belongs to $\V_\rho$, the submodule generated by pure Lie
monomials is isomorphic to $\Lie(n)$ and has zero intersection
with the submodule spanned by monomials containing an
associative product.

Let $\beta\ne0$. By the identity \eqref{Fd0}, we have
\[
[xy,z]=-\frac{\alpha}{\beta}xyz.
\]
Consider a monomial containing both operations. If a monomial contains a submonomial of the form
$a[b,c]$, then it vanishes by the identity\eqref{xbr}. Otherwise, it contains a submonomial of the form
$[ab,c]$ and using the identity above, we can reduce the number of Lie
brackets in the monomial. Repeating this procedure, we can
obtain that every monomial containing an associative
product is either zero or a scalar multiple of
$x_1\cdots x_n$.

If $\alpha=0$, then every commutative associative algebra
with zero Lie bracket belongs to $\V_\rho$. Hence,
\[
P_n(\V_\rho)\cong S^{(n)}\oplus\Lie(n).
\]
If $\alpha\neq0$, then by Lemma \ref{Fcons} we have
$xyzt=0$. Thus, for $n\ge4$,
\[
P_n(\V_\rho)\cong\Lie(n).
\]

Finally, let $\beta=0$. Then $\alpha\neq0$ and
identity~\eqref{Fd0} gives $xyz=0$.
By Lemma~\ref{qn}, the mixed multilinear component
is one-dimensional and is spanned by the symmetric
polynomial $q_n$. Consequently,
\[
P_n(\V_\rho)\cong S^{(n)}\oplus\Lie(n).
\]
This completes the proof.
\end{proof}

\begin{corollary}\label{nondist}
If $\delta=0$, then $L(\V_\rho)$ is not distributive.
\end{corollary}
\begin{proof}
By Theorem~\ref{d0}, $\Lie(6)$ is a direct summand
of $P_6(\V_\rho)$. By the theorem of Kra\'skiewicz
and Weyman (see~\cite[Chapter~8]{Reu}), the module
$S^{(4,1^2)}$ occurs in $\Lie(6)$ with multiplicity two.
By Proposition~\ref{crit}, the lattice $L(\V_\rho)$
is not distributive.


\end{proof}

\section{The case \texorpdfstring{$\delta\ne0$}{delta nonzero}}

In this section, we describe the multilinear components of the free algebra in $\V_\rho$ for $\delta\neq0$. 

Let $\delta\ne0$ and put $\lambda=-\gamma/\delta$.

\begin{lemma}\label{G51}
In $\TP$, the identity $G_{\gamma,\delta}(x,y,z)=0$ is equivalent to
\begin{equation}\label{lam}
[[x,y],z]=\lambda z[x,y].
\end{equation}
\end{lemma}

\begin{proof}
By using the Jacobi identity and the identity \eqref{cyc}, we have
$$G_{\gamma,\delta}(z,x,y)-G_{\gamma,\delta}(y,z,x)=$$ $$\gamma(2z[x,y]-x[y,z]-y[z,x])
+\delta(2[[x,y],z]-[[y,z],x]-[[z,x],y])$$
$$=3\gamma z[x,y]+3\delta[[x,y],z].$$

Since $G_{\gamma,\delta}(x,y,z)=0$ and $\delta\ne0$, we obtain
\[
[[x,y],z]=-\frac{\gamma}{\delta}z[x,y].
\]
Conversely, by identity~\eqref{lam}, we have
\[
G_{\gamma,\delta}(x,y,z)
=(\gamma+\delta\lambda)(x[y,z]+y[x,z])=0.
\]
This completes the proof.
\end{proof}

\begin{lemma}\label{G52}
Every transposed Poisson algebra satisfying~\eqref{lam} satisfies
\begin{equation}\label{lam2}
[[x,y]u,v]=\lambda[x,y]uv.
\end{equation}
\end{lemma}

\begin{proof}
Applying identities \eqref{tp} and \eqref{lam}, we obtain
\begin{align*}
2\lambda[x,y]uv
 &=2u[[x,y],v]=[u[x,y],v]+[[x,y],uv]\\
 &=[u[x,y],v]+\lambda[x,y]uv.
\end{align*}
This completes the proof of ~\eqref{lam2}.
\end{proof}

\begin{proposition}\label{metab}
Let $A$ be a transposed Poisson algebra with the
identity~\eqref{lam}. Then
\[
[A,A]^2=0,\qquad [[A,A],[A,A]]=0.
\]
In particular, if $\delta\neq0$, then both identities hold in every algebra of $\V_\rho$.
\end{proposition}

\begin{proof}
By identities~\eqref{tp} and~\eqref{lam2}, we have
\begin{align*}
2[x,y][u,v]
&=[[x,y]u,v]-[[x,y]v,u]\\
&=\lambda[x,y]uv-\lambda[x,y]vu=0.
\end{align*}
Hence, $[A,A]^2=0$. Using identity~\eqref{lam},
we obtain
\[
[[x,y],[u,v]]=\lambda[u,v][x,y]=0.
\]
The last equality follows from Lemma~\ref{G51}.
\end{proof}

\begin{theorem}\label{dn0}
Let $\delta\ne0$. Then every monomial of degree $n\ge4$
containing a Lie bracket vanishes in $\V_\rho$. Moreover,
for every $n\ge4$, we have
\[
P_n(\V_\rho)\cong
\begin{cases}
S^{(n)},&\alpha=0,\\
0,&\alpha\ne0.
\end{cases}
\]
\end{theorem}
\begin{proof}
Let us consider monomials of degree four. By
Lemma~\ref{Fcons}, every monomial containing exactly
one Lie bracket vanishes.

Using the identity~\eqref{lam}, we can
reduce the number of Lie brackets in a monomial until
no Lie bracket occurs directly as an argument of another
Lie bracket. Thus, by Lemma~\ref{Fcons}, it remains to
consider, up to a sign and a permutation of variables,
the following two monomials:
\[
[a,b][c,d],\qquad [c[a,b],d].
\]
By Proposition~\ref{metab}, we have $[a,b][c,d]=0$.
For the second monomial, using the identity \eqref{lam2} and
Lemma~\ref{Fcons}, we obtain
$$[c[a,b],d]=\lambda cd[a,b]=0.$$
Thus, every monomial of degree four which contains a Lie bracket vanishes.

Suppose the statement is true for monomials of degree $n-1$, where $n>4$. Let $w$ be a monomial of degree $n$ containing a Lie bracket. Replacing
the innermost binary operation with a new variable, we
obtain a monomial of degree $n-1$. If the resulting
monomial contains a Lie bracket, then $w=0$ by
the inductive hypothesis. Otherwise, $w$ contains exactly
one Lie bracket and has the form
\[
x_1\cdots x_{n-2}[x_{n-1},x_n],
\]
up to a permutation of variables. By the identity ~\eqref{Fc1},
we have $w=0$.

Therefore, $P_n(\V_\rho)$ is generated by the monomial
$x_1\cdots x_n$. If $\alpha\ne0$, this monomial
vanishes by the identity \eqref{Fc3}. If $\alpha=0$, every
commutative associative algebra with zero Lie bracket
belongs to $\V_\rho$. Therefore, $x_1\cdots x_n$ is nonzero
and generates a copy of $S^{(n)}$.
This completes the proof.
\end{proof}

\section{Distributive lattices}

\begin{proof}[Proof of Theorem~\ref{main}]
Since the additional defining identities of $\V_\rho$
have degree three, and substitutions cannot reduce
their degree, we have
$P_n(\V_\rho)=P_n(\TP)$ for $n=1,2$.
The degree-three component is given by
Proposition~\ref{cubicquot}, and the components
of degree $n\ge4$ are described in Theorems~\ref{d0}
and~\ref{dn0}.

If $\delta\ne0$, then all multilinear components
of $\V_\rho$ have no multiplicity. Therefore, by
Proposition~\ref{crit}, the lattice $L(\V_\rho)$ is
distributive. If $\delta=0$, then $L(\V_\rho)$ is not
distributive by Corollary~\ref{nondist}.

Now consider $(\V_\rho)_{\Lie}$.
If $\delta=0$, then it coincides with the variety of all
Lie algebras whose lattice of subvarieties is not
distributive, since $\Lie(6)$ is not multiply-free.
If $\delta\ne0$, then by Lemma~\ref{G51},
$(\V_\rho)_{\Lie}$ is the variety of Lie algebras
satisfying the identity $[[x,y],z]=0$.
Its only nonzero multilinear components are
$S^{(1)}$ and $S^{(1,1)}$. Thus, by
Proposition~\ref{crit}, its subvariety lattice
is distributive.  The last statement of the theorem follows from
Proposition~\ref{cubicquot}.
\end{proof}

The equivalence in Theorem~\ref{main} extends to all subvarieties of
every $\V_\rho$.

\begin{proposition}\label{liereduction}
Let $\rho\in\PP^1(\K)\times\PP^1(\K)$ and let
$\W\subseteq\V_\rho$. Denote by
$\W_{\Lie}$ the subvariety of $\W$ defined by $xy=0$, regarded as
a variety of Lie algebras. Then $L(\W)$ is distributive if and only if
$L(\W_{\Lie})$ is distributive.
\end{proposition}

\begin{proof}

If $\delta\ne0$, then by Theorem~\ref{main} the lattice $L(\V_\rho)$ is distributive. Since $\W_{\Lie}\subseteq\W\subseteq\V_\rho$, both $L(\W)$ and $L(\W_{\Lie})$ are distributive.

Now, let $\delta=0$. Then by Theorem~\ref{main}, for every $n\ge2$,
the kernel of the natural homomorphism
\[
P_n(\V_\rho)\longrightarrow\Lie(n),
\]
obtained by setting the associative product equal to zero, is either zero or isomorphic to $S^{(n)}$.

Consider the natural homomorphism
\[
P_n(\W)\longrightarrow P_n(\W_{\Lie}).
\]
Its kernel, denoted by $C_n$, is generated by monomials
containing the associative product. Since $\W\subseteq\V_\rho$,
the module $C_n$ is either zero or isomorphic to $S^{(n)}$.
By Maschke's theorem, we have:
\[
P_n(\W)\cong C_n\oplus P_n(\W_{\Lie}).
\]

Note that for $n\ge2$, the module $\Lie(n)$ does not contain a
trivial submodule. Indeed, every Lie polynomial
of degree $n$ in one variable is zero. Therefore, by
linearization every symmetric multilinear Lie polynomial of degree $n$ is zero.

Since $P_n(\W_{\Lie})$ is a quotient set of $\Lie(n)$,
it also has no trivial component. Consequently,
$P_n(\W)$ has no multiplicities if and only if
$P_n(\W_{\Lie})$ has no multiplicities.
The result follows from Proposition~\ref{crit}.
\end{proof}

\section{Lie-solvable transposed Poisson algebras}
In this section, we assume that
$\operatorname{char}\K\ne2$.
For subspaces $I,J$ of $A$, we denote by $IJ$ and $[I,J]$
the linear spans of the elements $xy$ and $[x,y]$,
respectively, where $x\in I$ and $y\in J$.
An ideal of the transposed Poisson algebra is a subspace
that is an ideal with respect to both operations. We study the relation between the Lie solvability
of the transposed Poisson algebra and the nilpotency of its commutator ideal.

We first recall the following result proved in
\cite[Proposition~2.6]{JH}.

\begin{lemma}\label{idl}
Let $I$ and $J$ be ideals of a transposed Poisson algebra
$A$. Then $[I,J]$ is an ideal of $A$.
\end{lemma}

\begin{proof}
By the Jacobi identity, $[I,J]$ is a Lie ideal of $A$.
Moreover, for all $a\in A$, $x\in I$ and $y\in J$,
by identity~\eqref{tp}, we have
\[
2a[x,y]=[ax,y]+[x,ay]\in[I,J].
\]
Thus, $[I,J]$ is also an ideal with respect to the
associative multiplication.
\end{proof}

The case $I=J$ of the following lemma appears in the
proof of~\cite[Theorem~23]{FO}.

\begin{lemma}\label{prodincl}
Let $I$ and $J$ be ideals of a transposed Poisson algebra
$A$. Then
\[
IJ[A,A]\subseteq[I,J].
\]
\end{lemma}

\begin{proof}
Let $a\in I$, $b\in J$ and $x,y\in A$.
By Lemma~\ref{fourvar}, we have
\[
2ab[x,y]=[xa,yb]+[xb,ya]\in[I,J].
\]
The desired inclusion follows.
\end{proof}

Let us define the derived series of $A$ as follows:
\[
A^{(0)}=A,\qquad
A^{(k+1)}=[A^{(k)},A^{(k)}],\quad k\ge0.
\]
By Lemma~\ref{idl}, every $A^{(k)}$ is an ideal of $A$.
A transposed Poisson algebra $A$ is called Lie-solvable
if $A^{(s)}=0$ for some $s\ge1$. The smallest such $s$
is called the derived length of $A$.

\begin{theorem}\label{solv}
Let $A$ be a transposed Poisson algebra over a field
of characteristic different from two. Then
\begin{equation}\label{incl}
[A,A]^{2^k-1}\subseteq A^{(k)},\qquad k\ge1.
\end{equation}
In particular, if $A^{(k)}=0$ for some $s\ge1$, then
$[A,A]^{2^k-1}=0$.
\end{theorem}

\begin{proof}
We prove the inclusion~\eqref{incl} by induction on $k$.
For $k=1$, we have $A^{(1)}=[A,A]$.
Assume that the inclusion holds for some $k\ge1$.
Since, $A^{(k)}$ is an ideal of $A$ by Lemma~\ref{idl},
using the induction hypothesis and Lemma~\ref{prodincl},
we obtain
\begin{align*}
[A,A]^{2^{k+1}-1}
&=[A,A]^{2^k-1}[A,A]^{2^k-1}[A,A]\\
&\subseteq A^{(k)}A^{(k)}[A,A]\\
&\subseteq [A^{(k)},A^{(k)}]=A^{(k+1)}.
\end{align*}
This completes the induction and the proof.
\end{proof}

The following example shows that the exponent in
Theorem~\ref{solv} is best possible.

\begin{example}\label{sharp}
Let $s\ge2$, $N=2^s-1$, and $A=\K[x]/(x^N)$.
Since the derivation $D=x\frac{d}{dx}$ preserves
the ideal $(x^N)$, it induces a derivation of $A$.
By the bracket~\eqref{derbr}, we have
\[
[x^i,x^j]=(j-i)x^{i+j}.
\]

Let us show that
\begin{equation}\label{sharpseries}
[(x^r),(x^r)]=(x^{2r+1}),\qquad r\ge0.
\end{equation}
By the above formula, $(x^r)$ is an ideal of $A$
and
\[
[(x^r),(x^r)]\subseteq(x^{2r+1}).
\]
On the other hand, we have
\[
[x^r,x^{r+1}]=x^{2r+1}.
\]
Since $[(x^r),(x^r)]$ is an ideal of $A$ by
Lemma~\ref{idl}, we have the reverse inclusion.

Using equality~\eqref{sharpseries}, by induction on $k$,
we obtain
\[
A^{(k)}=(x^{2^k-1}),\qquad k\ge0.
\]
In particular, $A^{(s)}=0$ and $[A,A]=(x)$. However,
\[
[A,A]^{2^s-2}=(x^{N-1})\ne0.
\]
Thus, the exponent $2^s-1$ in Theorem~\ref{solv}
is best possible, even for unital transposed Poisson
algebras.
\end{example}

The converse of the last statement of Theorem~\ref{solv}
does not hold in general. Indeed, let us consider the Lie algebra
$A=\mathfrak{sl}_2(\K)$ with zero associative multiplication.
Then $[A,A]^2=0$, whereas $A^{(k)}=A$ for all $k\geq1$. Thus, $A$ is not Lie-solvable.

We now consider the case of unital transposed Poisson
algebras. Recall that if $1\in A$, then the linear map
$D\colon A\to A$ defined by $D(x)=[1,x]$ is a derivation
of the associative algebra $A$, see~\cite{BBGW}, and
\begin{equation}\label{unital}
[x,y]=xD(y)-yD(x).
\end{equation}

Indeed, putting $z=1$ in~\eqref{cyc}, we obtain
identity~\eqref{unital}. Moreover, by the identity~\eqref{tp},
we have
\[
2xD(y)=[x,y]+[1,xy]
=xD(y)-yD(x)+D(xy).
\]
Hence,
\[
D(xy)=xD(y)+yD(x).
\]
\begin{proposition}\label{unitincl}
Let $A$ be a unital transposed Poisson algebra and put
$I=[A,A]$. Then
\[
I^{n+m+1}\subseteq[I^n,I^m]\subseteq I^{n+m},
\qquad n,m\ge1.
\]
Consequently, for every $k\ge1$, we have
\[
\gamma_k(I)\subseteq I^k,\qquad
A^{(k)}\subseteq I^{2^{k-1}},
\]
where $\gamma_1(I)=I$ and
$\gamma_{k+1}(I)=[\gamma_k(I),I]$.
\end{proposition}

\begin{proof}
By Lemma~\ref{idl}, $I$ is an ideal of $A$.
Since $D(A)=[1,A]\subseteq I$, we have $D(I)\subseteq I$.
Moreover, since $D$ is a derivation, we obtain
$D(I^m)\subseteq I^m$ for every $m\ge1$.
By~\eqref{unital}, we have
\[
[I^m,A]\subseteq I^mD(A)+AD(I^m)\subseteq I^m.
\]
Thus, every $I^m$ is an ideal of $A$.

Applying Lemma~\ref{prodincl} to $I^n$ and $I^m$,
we obtain
\[
I^{n+m+1}=I^nI^m[A,A]\subseteq[I^n,I^m].
\]
On the other hand, by definition of bracket~\eqref{unital}, we have
\[
[I^n,I^m]\subseteq
I^nD(I^m)+I^mD(I^n)\subseteq I^{n+m}.
\]

We prove the last two inclusions by induction on $k$.
For $k=1$, we have $\gamma_1(I)=A^{(1)}=I$.
Suppose that both inclusions hold for some $k\ge1$.
Then, by the inclusions obtained above, we have
\[
\gamma_{k+1}(I)
=[\gamma_k(I),I]
\subseteq[I^k,I]\subseteq I^{k+1}
\]
and
\[
A^{(k+1)}
=[A^{(k)},A^{(k)}]
\subseteq[I^{2^{k-1}},I^{2^{k-1}}]
\subseteq I^{2^k}.
\]
This completes the proof.
\end{proof}

 In Example~\ref{sharp} with $s=3$, we have $I=(x)$ and
\[
[I,I]=I^3\ne I^2.
\]
On the other hand, since $[x,x^2]=x^3$ and $[I,I^2]$
is an associative ideal by Lemma~\ref{idl}, we have
\[
[I,I^2]=I^3\ne I^4.
\]
Thus, both bounds in Proposition~\ref{unitincl} are sharp.

\begin{theorem}\label{unitthm}
Let $A$ be a unital transposed Poisson algebra over a field
of characteristic different from two. The following
conditions are equivalent:
\begin{enumerate}
\item $A$ is Lie-solvable;
\item $[A,A]$ is nilpotent as an associative algebra;
\item $[A,A]$ is nilpotent as a Lie algebra.
\end{enumerate}
Moreover, if $A^{(s)}=0$, then
\[
[A,A]^{2^s-1}=0,
\]
and the Lie algebra $[A,A]$ is nilpotent of class
at most $2^s-2$.
\end{theorem}

\begin{proof}
Put $I=[A,A]$.
By Theorem~\ref{solv} and Proposition~\ref{unitincl},
we have
\[
I^{2^k-1}\subseteq A^{(k)}\subseteq I^{2^{k-1}},
\qquad k\ge1.
\]
Therefore,, conditions (1) and (2) are equivalent.

Similarly, by Proposition~\ref{unitincl}, we have
\[
I^{2k-1}\subseteq\gamma_k(I)\subseteq I^k,
\qquad k\ge1.
\]
Therefore, conditions (2) and (3) are equivalent.

Finally, if $A^{(s)}=0$, then $I^{2^s-1}=0$.
Consequently,
\[
\gamma_{2^s-1}(I)\subseteq I^{2^s-1}=0.
\]
Thus, the nilpotency class of the Lie algebra $I$
is at most $2^s-2$.
\end{proof}

\begin{remark}
If $A$ is a Lie-metabelian transposed Poisson algebra,
then $[A,A]^3=0$ by Theorem~\ref{solv}.
Example~\ref{sharp} with $s=2$ shows that this bound
is sharp. However, for every algebra $A\in\V_\rho$
with $\delta\ne0$, Proposition~\ref{metab} gives
the stronger identity $[A,A]^2=0$.
\end{remark}

\section*{Acknowledgments}

The author thanks Professor Nurlan Ismailov for valuable discussions
and Professor Bakhrom Omirov for the invitation to visit
the Institute for Advanced Study in Mathematics at
Harbin Institute of Technology. The author is also grateful
to the Institute for its hospitality and excellent working
conditions, where this work was completed. The author used ChatGPT to improve the English language and readability of the manuscript. 

\textbf{Declaration of interests.}  The author states that there is no conflict of interest.

\textbf{Data availability statement}
No external datasets were used in this study.

\end{document}